\documentclass[10pt]{amsart}
\usepackage{latexsym,amsfonts,amssymb,epsfig,verbatim}
\usepackage{amsmath, latexsym, graphics, textcomp}
\usepackage{amsthm}
\usepackage{pinlabel}
\usepackage[only,ssearrow]{stmaryrd}
\usepackage{geometry}
\usepackage{xcolor,tikz}
\usepackage{colortbl}
\arrayrulecolor{black!20}
\definecolor{arcblue}{HTML}{2065A3}
\definecolor{arcorange}{HTML}{BC5426}
\definecolor{arcgreen}{HTML}{287853}
\usepackage[all,2cell,dvips]{xy}
\newcommand{\nc}{\newcommand}
\nc{\dmo}{\DeclareMathOperator}
\nc{\nt}{\newtheorem}
\nt{thm}{Theorem}[section]
\nt{lemma}[thm]{Lemma}
\nt{prop}[thm]{Proposition}
\nt{question}[thm]{Question}
\nt{cor}[thm]{Corollary}
\nt{fact}[thm]{Fact}
\nt{problem}[thm]{Problem}
\nt{conjecture}[thm]{Conjecture}
\theoremstyle{definition}
\nt{example}[thm]{Example}
\nt{remark}[thm]{Remark}
\theoremstyle{plain}
\newcommand{\cut}{\mathbin{\ssearrow}}

\dmo{\Stab}{Stab}
\nc{\Z}{\mathbb{Z}}
\nc{\R}{\mathbb{R}}
\nc{\Q}{\mathbb{Q}}
\nc{\margin}[1]{\marginpar{\tiny #1}}
\nc{\p}[1]{\smallskip\noindent{{\bf #1}}}
\nc{\q}[1]{\smallskip\noindent\emph{#1.}}

\begin{document}

\title{A Direct Derivation of Humphries Generators}

\author{Shuxian Song}

\begin{abstract}
We give a short, direct proof that the Humphries generators indeed form generating sets for mapping class groups. Our argument establishes generation inductively using actions on curve and arc graphs, without starting from the larger Lickorish generating set. We also prove the minimality of the Humphries generating sets among generating sets consisting of Dehn twists.

\end{abstract}

\maketitle

\section{Introduction}
\label{sec:intro}

\begin{figure}[htbp]
    \centering
    \includegraphics[width=\textwidth]{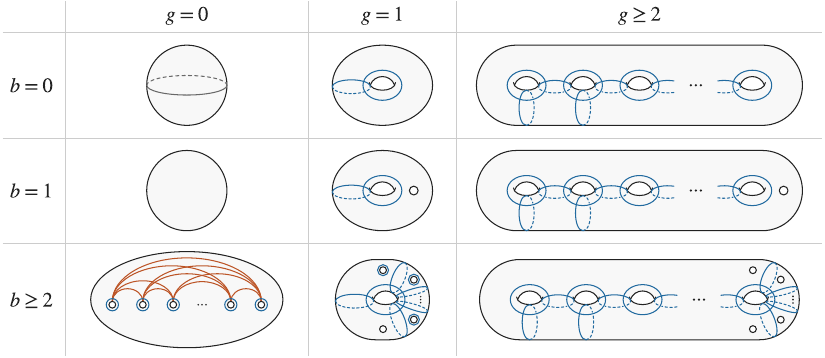}
    \caption{Curves and arcs determining the Humphries generators.}
    \label{f1}
\end{figure}

Let $S = S_g^b$ be a compact, connected, and orientable surface of genus $g$ with $b$ boundary components. Let $\mathrm{Homeo}^+(S, \partial S)$ be the group of orientation-preserving homeomorphisms of $S$ that restrict to the identity on the boundary $\partial S$. The \emph{mapping class group of $S$}, denoted $\mathrm{Mod}(S)$, is defined as the group of isotopy classes of such homeomorphisms:
$$\mathrm{Mod}(S) = \pi_0(\mathrm{Homeo}^+(S, \partial S)).$$
Let $\mathrm{Humph}(S)$ be the set of Dehn twists determined by the curves and arcs in Figure \ref{f1}. 

In this paper, we present a direct proof of the following theorem,  which Humphries~\cite{Humphries1979} proved for closed surfaces of genus at least two.

\begin{thm}\label{thm1}
    For all $g, b \geq 0$, the mapping class group of $S_g^b$ is generated by $\mathrm{Humph}(S_g^b)$.
\end{thm}

\begin{figure}[htbp]
    \centering
    \includegraphics[width=0.6\textwidth]{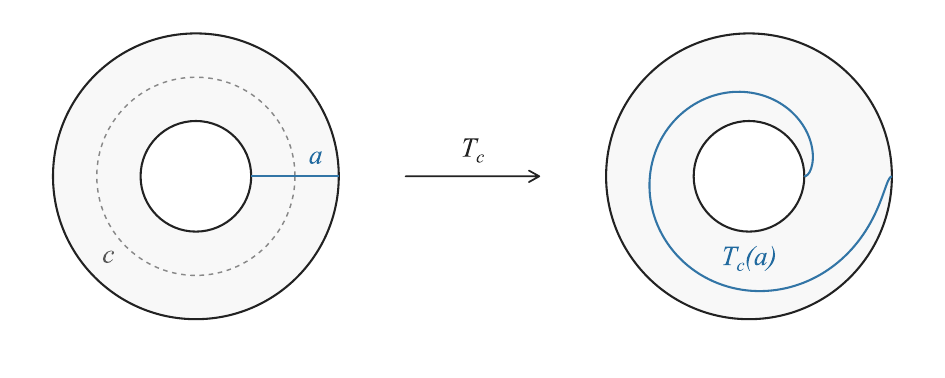}
    \caption{The Dehn twist $T_c$ sends the arc $a$ to $T_c(a)$ while fixing its endpoints.}
    \label{DT}
\end{figure}

Dehn twists, the elements of the mapping class group that appear in Theorem~\ref{thm1}, are described explicitly as follows. Given a simple closed curve $c\subset S$, we may cut out an annular neighborhood of $c$, twist one boundary component of the annulus by $2\pi$, and glue it back. The resulting homeomorphism defines a Dehn twist about $c$. For each simple closed curve $c$, there are two choices of direction in which to twist its annular neighborhood. We take $T_c$ to be the left Dehn twist shown in Figure~\ref{DT}. Its inverse $T_c^{-1}$ twists in the opposite direction. Products act from right to left.

Each curve in Figure~\ref{f1} determines the Dehn twist about that curve. If the curve is parallel to a boundary component, the twist can be performed in an annular neighborhood of that boundary component. Each arc $a$ determines the Dehn twist about the boundary component of $N$ that lies in the interior of $S$, where $N$ is a regular neighborhood of the union of $a$ and the two boundary components it joins. When $S$ is the sphere or the disk, $\mathrm{Humph}(S)$ is the empty set, which generates the trivial group.

We refer to $\mathrm{Humph}(S)$ as the \emph{Humphries generating set} and its elements as the \emph{Humphries generators}. In this paper, we extend the term Humphries generating set to surfaces of genus zero.

\q{The standard proof} It is a classical result of Dehn \cite{Dehn1938} that $\mathrm{Mod}(S)$ is finitely generated by Dehn twists. The elegant generating set was given by Humphries \cite{Humphries1979}, who showed that, for $g\geq 2$, the $2g+1$ Dehn twists in $\mathrm{Humph}(S_g)$ generate $\mathrm{Mod}(S_g)$.

The standard proof of generation starts with the larger Lickorish generating set and expresses the additional twists in terms of the Humphries generators; see \cite[Section~4.4.3]{MCG}.
For surfaces of positive genus with boundary, one first uses the Birman exact sequence to obtain generators for the pure mapping class group of the corresponding punctured surface. Lifts of these generators, together with the boundary twists, generate $\mathrm{Mod}(S_g^b)$. When $g\geq2$, the boundary twists can be eliminated using the star relation,  which we recall in Section~\ref{sec:generation}. When $g=1$, we retain $b-1$ boundary twists in the generating set; see \cite[Section~4.4.4]{MCG}.

\q{Minimality} Humphries \cite{Humphries1979} also showed that, for $g\geq 2$, any generating set of $\mathrm{Mod}(S_g)$ consisting solely of Dehn twists contains at least $2g+1$ elements. Andrew Putman \cite{Putman2026} suggested an extension of Humphries's argument to surfaces of genus at least two with boundary. We prove the following minimality result for all
compact surfaces.

\begin{thm}\label{thm:minimality}
    For all $g, b \geq 0$, the Humphries generating set $\mathrm{Humph}(S_g^b)$ has minimum cardinality among all generating sets of $\mathrm{Mod}(S_g^b)$ consisting of Dehn twists.
\end{thm}

\begin{figure}[htbp]
    \centering
    \includegraphics[width=\textwidth]{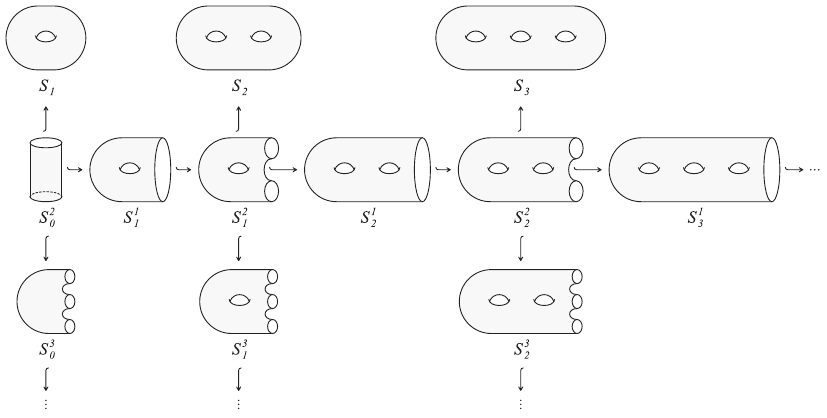}
    \caption{The incompressible inclusions used in the induction.}
    \label{f2}
\end{figure}

\q{The induction} Our proof of Theorem~\ref{thm1} is based on induction with respect to the following poset. Compact surfaces other than the sphere and disk, considered up to homeomorphism, form a poset under incompressible inclusions; see Figure~\ref{f2}.

Each incompressible inclusion used in the induction induces a corresponding homomorphism between the associated mapping class groups. Moreover, these homomorphisms send the Humphries generators for the smaller surface to the Humphries generators for the larger surface (or to products of these generators and their inverses in the genus-zero case), and we exploit this compatibility to carry out an induction on this poset.

\q{Outline of the paper} The proof proceeds by letting the mapping class groups act on certain graphs and using vertex stabilizers and representatives of edge orbits to obtain the desired generating sets.
In Section~\ref{sec:graphs} we define these graphs and establish their connectivity properties. 
For surfaces of positive genus, we use the actions on these graphs to prove Theorem~\ref{thm1} in Section~\ref{sec:generation}, with base case $S_{0}^2 $ (an annulus). Its mapping class group is isomorphic to $\Z$, generated by the Dehn twist about the core curve. 
For surfaces of genus zero with $b \geq 3$, we use the same method to prove Theorem~\ref{thm1} in Section~\ref{sec:genus-zero}, starting with the pair of pants $S_0^3$. The mapping class group of $S_0^3$ is isomorphic to $\Z^3$ and is generated by the Dehn twists about its three boundary components.
For the sphere and the disk, the mapping class group is trivial. These cases complete the proof of Theorem~\ref{thm1}.
Finally, in Section~\ref{sec:minimality}, we prove Theorem~\ref{thm:minimality} on the minimality of the Humphries generating sets.

\q{Acknowledgments}
I am deeply grateful to my advisor, Dan Margalit, for suggesting this project and for his generous guidance and encouragement throughout. I appreciate his thoughtful comments on earlier drafts of this paper. I also thank Andrew Putman for suggesting the argument that extends Humphries's minimality result to surfaces with boundary.

\q{Use of AI}
The author developed the mathematical arguments of this paper. GPT-6.2 and GPT-6.3 were used to check grammar, improve the exposition, and create the figures.

\section{Curve Graphs and Arc Graphs}
\label{sec:graphs}

In this section, we introduce the curve graph $\hat{\mathcal N}(S)$ and the arc graph $\mathcal{N\!A}(S)$ used in the proof of Theorem~\ref{thm1} and discuss their connectedness. We give a direct proof that $\mathcal{N\!A}(S)$ is connected; see Proposition~\ref{NA1}.

\q{Closed surfaces}
For a closed surface $S$, let $\hat{\mathcal{N}}(S)$ denote the graph whose vertices are isotopy classes of nonseparating simple closed curves in $S$. Two vertices $u,v$ span an edge if their geometric intersection number $i(u,v)$ is one.

\q{Surfaces with boundary}
A simple proper arc is an embedding of $[0,1]$ into $S$ that meets $\partial S$ or marked points exactly at its endpoints. All arcs are unoriented, and all isotopies of arcs are taken relative to their endpoints. For isotopy classes $u,v$, the geometric intersection number $i(u,v)$ counts only intersections in their interiors.
We say that two isotopy classes of arcs are \emph{disjoint} if $i(u,v)$ is zero, or equivalently, if they admit representatives that intersect only at their endpoints.

Suppose that $S=S_g^b$ with $b\geq1$. When $b=1$, fix two distinct points $x,y\in\partial S$. When $b\geq2$, fix points $x,y$ on distinct boundary components of $S$.

Let $\mathcal{N\!A}(S)$ denote the graph whose vertices are isotopy classes of nonseparating simple proper arcs in $S$ joining $x$ to $y$. Two distinct vertices $u$ and $v$ span an edge if they admit disjoint representatives $\gamma\in u$ and $\eta\in v$ such that
$$
S\setminus(\gamma\cup\eta) \text{ is connected.}
$$

Different choices of endpoints and boundary components give isomorphic graphs. We therefore omit these choices from the notation.

Farb and Margalit \cite[Lemma~4.5]{MCG} prove that $\hat{\mathcal N}(S)$ is connected. The connectedness of $\mathcal{N\!A}(S)$ for all surfaces of positive genus with boundary follows from more general results originating in Harer's
work \cite{Harer}. A gap in Harer's proof concerning the connectivity of a related arc complex was filled by Wahl \cite[Theorem~2.3]{Wahl2008}; see also \cite[Theorem~4.8]{WahlSurvey} for a detailed treatment of the nonseparating arc complex.

The main goal of this section is to prove the following proposition.

\begin{prop}\label{NA1}
    Let $S=S_g^b$ with $g\geq1$ and $b\geq1$. Then $\mathcal{N\!A}(S)$ is connected.
\end{prop}

\q{Auxiliary arc graphs}
We introduce two auxiliary arc graphs, $\mathcal{N\!A}(\widehat S,p)$ and $\mathcal{N\!A}_{(0)}(S)$, for the proof of Proposition~\ref{NA1}.

For $S=S_g^1$ with $g\geq 1$, let $\widehat{S}$ be the surface obtained from $S$ by capping the boundary component with a disk with a marked point $p$ in its interior. Let $\mathcal{N\!A}(\widehat S, p)$ be the graph whose vertices are isotopy classes of nonseparating simple arcs from $p$ to $p$.
Such an arc is embedded except for its coinciding endpoints. Two vertices span an edge if they are disjoint.

For $S=S_g^b$ with $b\geq2$, let $\mathcal{N\!A}_{(0)}(S)$ denote the graph with the same vertices as $\mathcal{N\!A}(S)$, in which two distinct vertices span an edge if they are disjoint. Here we do not require their representatives to have nonseparating union. Thus
$$
\mathcal{N\!A}(S)\subseteq\mathcal{N\!A}_{(0)}(S).
$$

\q{Idea of the proof of Proposition~\ref{NA1}}
We prove the cases $b=1$ and $b\geq2$ in Sections~\ref{subsec:NA1} and~\ref{subsec:NA2}, respectively. In each case, we first establish the connectedness of the corresponding auxiliary graph using arc surgeries as in Hatcher's proof \cite{contractible}.

For $b=1$, the capping procedure induces a map on vertices from $\mathcal{N\!A}(S)$ to $\mathcal{N\!A}(\widehat S,p)$. We call the preimage of each vertex a fiber. We first connect any two vertices in the same fiber by a path in $\mathcal{N\!A}(S)$. We then find a path connecting the fibers over any two adjacent vertices of $\mathcal{N\!A}(\widehat S,p)$.

For $b\geq2$, we modify paths in $\mathcal{N\!A}_{(0)}(S)$ by removing the bad edges, namely those edges that do not belong to $\mathcal{N\!A}(S)$.

The following diagram summarizes the proof of Proposition~\ref{NA1}.

\begin{center}
    \small
    \renewcommand{\arraystretch}{1.55}
    \begin{tabular}{@{}c@{\quad}|@{\quad}c@{}}
        {\normalsize\textbf{Section~\ref{subsec:NA1}} ($b=1$)} &
        {\normalsize\textbf{Section~\ref{subsec:NA2}} ($b\geq2$)} \\
        \hline
        Lemma~\ref{NAconnected}: $\mathcal{N\!A}(\widehat S,p)$ is connected &
        Lemma~\ref{NA2-connected}: $\mathcal{N\!A}_{(0)}(S)$ is connected \\
        $\Bigg\downarrow$\rlap{\quad\parbox[c]{78pt}{%
        \footnotesize\raggedright\itshape
        Use the fibers of\\the map on vertices}} &
        $\Bigg\downarrow$\rlap{\quad\parbox[c]{78pt}{%
        \footnotesize\raggedright\itshape
        Modify paths in\\$\mathcal{N\!A}_{(0)}(S)$}} \\
        Proposition~\ref{NA1} ($b=1$): $\mathcal{N\!A}(S)$ is connected &
        Proposition~\ref{NA1} ($b\geq2$): $\mathcal{N\!A}(S)$ is connected
    \end{tabular}
\end{center}

\subsection{One boundary component}
\label{subsec:NA1}

Throughout this subsection, let $S=S_g^1$ with $g\geq 1$. Let $\widehat S$ be obtained by capping the boundary component of $S$ with a disk with a marked point $p$.

\begin{lemma}\label{NAconnected}
    The graph $\mathcal{N\!A}(\widehat S, p)$ is connected. 
\end{lemma}

\begin{proof}

Let $\gamma$ and $\eta$ be two nonisotopic nonseparating arcs in $\widehat S$, chosen in minimal position. We will construct a path from $[\gamma]$ to $[\eta]$ in $\mathcal{N\!A}(\widehat S, p)$ by performing surgery on $\gamma$ along $\eta$.
If their interiors intersect, let $q$ be the first intersection along $\eta$ starting from one of its endpoints. 
Cutting $\gamma$ at $q$ and surgering along this initial segment of $\eta$ produces two arcs $\gamma_1,\gamma_2$.
Both have interiors disjoint from $\gamma$, and fewer intersections with $\eta$. Moreover,
$$
[\gamma]=[\gamma_1]+[\gamma_2] \quad\text{in }H_1(\widehat S;\mathbb{Z}/2\mathbb{Z}).
$$
An arc is nonseparating exactly when its mod-2 homology class is nonzero. Thus at least one of $\gamma_1,\gamma_2$ is nonseparating. We keep one such arc and repeat the surgery to obtain the desired path.
\end{proof}

For a finite union $\Gamma$ of arcs and simple closed curves with pairwise disjoint interiors, we write $S\cut\Gamma$ for the compact surface obtained by cutting $S$ along $\Gamma$, or equivalently by removing an open regular neighborhood of $\Gamma$. 

\begin{figure}[htbp]
    \centering
    \includegraphics[width=0.6\textwidth]{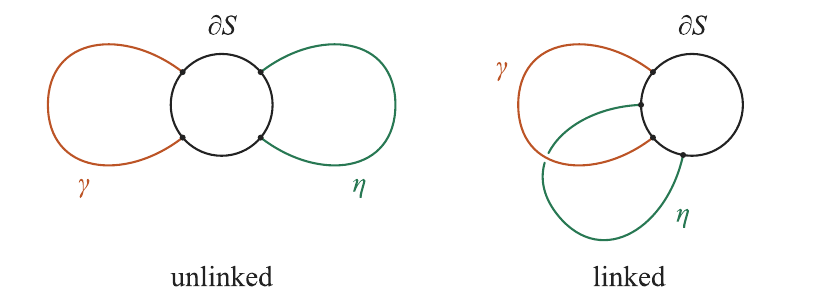}
    \caption{Unlinked (left) and linked (right) arcs after a small perturbation of their endpoints.}
    \label{linked-unlinked}
\end{figure}

Let $\gamma$ and $\eta$ be simple proper arcs with disjoint interiors and endpoints on the same boundary component. If they share endpoints, we perturb their endpoints along the boundary so that all four endpoints are distinct and the arcs remain disjoint.
We say that $\gamma,\eta$ are \emph{linked} if their endpoints alternate on the boundary component, and \emph{unlinked} otherwise; see Figure~\ref{linked-unlinked}.

The following lemma gives a sufficient condition for two vertices of $\mathcal{N\!A}(S)$ to span an edge.

\begin{lemma}\label{linked}
    If two simple proper arcs $\gamma$ and $\eta$ joining $x$ to $y$ have disjoint interiors and are linked, then $[\gamma]$ and $[\eta]$ span an edge in $\mathcal{N\!A}(S)$.
\end{lemma}

\begin{proof}
    Two linked arcs are nonseparating, since otherwise the endpoints of one arc would lie in different components of the surface obtained by cutting along the other. Moreover, cutting along one makes the other join two distinct boundary components. Thus their union is also nonseparating.
\end{proof}

\begin{remark}\label{linked-genus-one}
    When $g=1$, the sufficient condition in Lemma~\ref{linked} is also necessary. Suppose $u$ and $v$ span an edge in $\mathcal{N\!A}(S_1^1)$. We perturb the endpoints of their representatives so that they are disjoint even on the boundary. Cutting along a simple proper arc representing $u$, we obtain an annulus as shown in Figure~\ref{NA1_1}. If they are unlinked, then a representative of $v$ cuts off a disk in the annulus.
    This either makes $v$ inessential in $S_1^1$ or shows that $u=v$, a contradiction. Hence every edge of $\mathcal{N\!A}(S_1^1)$ is linked.

    \begin{figure}[htbp]
        \centering
        \includegraphics[width=0.6\textwidth]{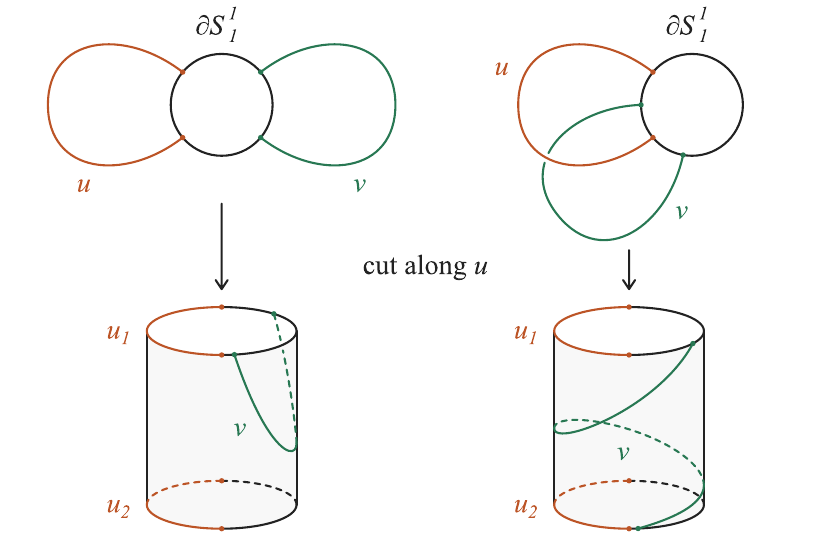}
        \caption{Unlinked (left) and linked (right) arcs, before and after cutting along $u$. The arcs $u_1,u_2$ are the two copies of $u$ on the cut surface.}
        \label{NA1_1}
    \end{figure}
\end{remark}

\begin{proof}[Proof of Proposition~\ref{NA1} for $b=1$]
    The capping procedure induces a map on vertices
    $$ \pi:\mathcal{N\!A}(S)\longrightarrow \mathcal{N\!A}(\widehat S,p).$$
    For each vertex $w$ of $\mathcal{N\!A}(\widehat S,p)$, we call $\pi^{-1}(w)$ its fiber.

    The idea of the proof is to connect any two vertices in the same fiber by a path in $\mathcal{N\!A}(S)$, and to find a path in $\mathcal{N\!A}(S)$ connecting the fibers over any two adjacent vertices of $\mathcal{N\!A}(\widehat S,p)$.
    Since $\mathcal{N\!A}(\widehat S,p)$ is connected, these two steps will give the connectedness of $\mathcal{N\!A}(S)$.

    We first claim that each fiber of $\pi$ is an orbit of the half twist $h$ about $\partial S$. Here $h$ is supported on an annular neighborhood $N$ of $\partial S$ and rotates $\partial S$ to exchange $x$ and $y$. Its square $h^2$ is the Dehn twist about $\partial S$. Although $h$ does not represent an element of $\mathrm{Mod}(S)$, it induces an automorphism of $\mathcal{N\!A}(S)$.

    Choose an identification of $\partial S$ with $S^1$ under which $x$ and $y$ are antipodal. Consider smooth nonseparating proper embeddings $a:[0,1]\hookrightarrow S$ where $a(0),a(1)$ are antipodal, and let $\sim$ denote the equivalence relation given by reparameterizations, including orientation-reversing ones.
    Define
    $$E=\{a:[0,1]\hookrightarrow S\}/\sim,$$
    $$F=\{a:[0,1]\hookrightarrow S\mid\{a(0),a(1)\}=\{x,y\}\}/\sim.$$
    Identify $\mathbb{RP}^1$ with the space of unordered antipodal pairs on $\partial S$, and define $q:E\to\mathbb{RP}^1$ by $q(a)=\{a(0),a(1)\}$.
    Small rotations of the pair of endpoints extend over $N$ and give local trivializations. Thus $q$ is a fiber bundle with fiber $F$
    $$F\longrightarrow E\xrightarrow{q}\mathbb{RP}^1.$$
    Since $\mathbb{RP}^1$ is homeomorphic to a circle, the long exact sequence of this bundle gives
    $$\mathbb Z\longrightarrow\pi_0(F) \longrightarrow\pi_0(E)\longrightarrow 1.$$

    The set $\pi_0(F)$ is the vertex set of $\mathcal{N\!A}(S)$. Collapsing $\partial S$ identifies $\pi_0(E)$ with the vertex set of $\mathcal{N\!A}(\widehat S,p)$. Under these identifications, the inclusion $F\hookrightarrow E$ induces the map $\pi$ on vertices.

    A generator of the fundamental group of the base acts on $\pi_0(F)$ by the half twist $h$. By exactness, the fibers of $\pi_0(F)\to\pi_0(E)$ are precisely the orbits of this action. Hence
    $$ \pi^{-1}(\pi([a]))=\{[h^k(a)]:k\in\mathbb Z\}.$$

    We next connect any two vertices in the same fiber. Since every fiber is an orbit of $h$, it suffices to connect $[a]$ to $[h(a)]$ for any nonseparating arc $a$. Note that $i([a],[h(a)])=1$, so they are not adjacent in $\mathcal{N\!A}(S)$. We will connect them through a vertex outside the fiber.

    Up to a change of coordinates, we may assume that the arcs $a$ and $h(a)$ are as shown in Figure~\ref{boundary-half-twist}, where we have chosen the representatives to agree outside $N$. As indicated in the figure, we may choose an arc $b$ disjoint from both $a$ and $h(a)$ and linked with each of them. By Lemma~\ref{linked}, $[a]$ and $[h(a)]$ can be connected through $[b]$.

    \begin{figure}[htbp]
        \centering
        \includegraphics[width=0.6\textwidth]{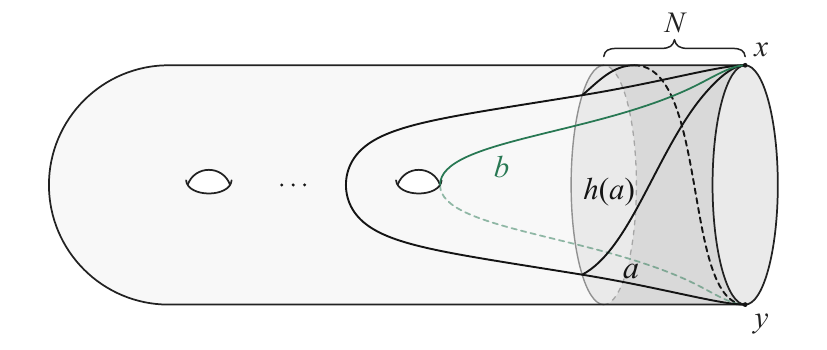}
        \caption{An arc $b$ with interior disjoint from $a$ and $h(a)$.}
        \label{boundary-half-twist}
    \end{figure}

    Finally, we show that  fibers over any two adjacent vertices of $\mathcal{N\!A}(\widehat S,p)$ can be joined by a path in $\mathcal{N\!A}(S)$. Take two arcs with disjoint interiors representing such an edge. After removing a small disk about $p$, we identify the remaining surface with $S$. We then move one endpoint of each arc to $x$ and the other to $y$, keeping the interiors disjoint. Let $\gamma$ and $\eta$ be the resulting arcs.

    If $\gamma$ and $\eta$ are linked, then $[\gamma]$ and $[\eta]$ span an edge by Lemma~\ref{linked}. The same holds if they are unlinked but their union is nonseparating.  Now suppose that $\gamma$ and $\eta$ are unlinked, and $S\cut(\gamma\cup\eta)$ has two components. The two components have three boundary components in total, indicated in Figure~\ref{NA1_2}. Since neither $\gamma$ nor $\eta$ is separating, one subsurface $Q_1$ has $\delta_1\cup\delta_2$ as its boundary and the other subsurface $Q_2$ has $\delta_3$ as its boundary. Moreover, $Q_2$ must have positive genus since $\gamma$ is not isotopic to $\eta$.

    Thus we can pick a nonseparating arc $c$ in $Q_2$ joining $x$ to $y$ such that $i([\gamma],[c])=i([c],[\eta])=0$, with $\gamma\cup c$ and $c\cup\eta$ being nonseparating. Indeed, up to a change of coordinates, $\gamma$ and $\eta$ are in the configuration shown in Figure~\ref{NA1_2} and $c$ may be chosen as indicated in the figure.

    \begin{figure}[htbp]
        \centering
        \includegraphics[width=0.95\textwidth]{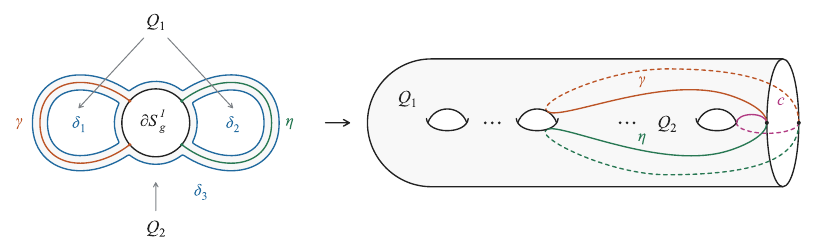}
        \caption{Inserting a nonseparating arc $c$ in $Q_2$ between $\gamma$ and $\eta$.}
        \label{NA1_2}
    \end{figure}

    Thus $[\gamma]$ and $[\eta]$ can be connected through $[c]$ in $\mathcal{N\!A}(S)$. This completes the proof that $\mathcal{N\!A}(S)$ is connected.
\end{proof}

\subsection{At least two boundary components}
\label{subsec:NA2}
In this subsection, we first prove that the auxiliary graph $\mathcal{N\!A}_{(0)}(S)$ is connected. We then establish the connectedness of $\mathcal{N\!A}(S)$ by removing the bad edges from paths in $\mathcal{N\!A}_{(0)}(S)$.

We use the same surgery argument as in the proof of Lemma~\ref{NAconnected} to prove the following lemma. We include the case $g=0$ since we will also use this result in Section~\ref{sec:genus-zero}.

\begin{lemma}\label{NA2-connected}
    For all $g\geq 0$ and $b\geq 2$, the graph $\mathcal{N\!A}_{(0)}(S_g^b)$ is connected.
\end{lemma}

\begin{figure}[htbp]
    \centering
    \makebox[\textwidth][c]{\includegraphics[width=120mm]{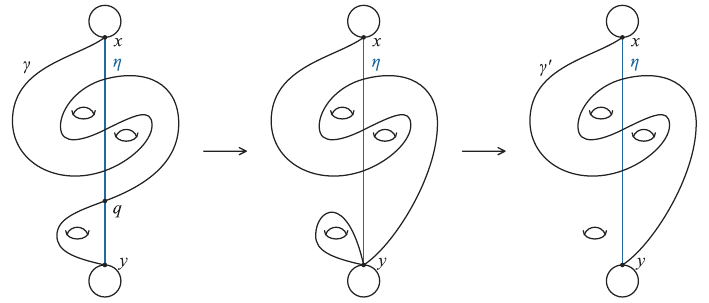}}
    \caption{Surgery on $\gamma$ along $\eta$ at the first intersection $q$ from $y$. The middle diagram shows both resulting arcs. In the final diagram, we discard the $y$-$y$ arc and keep only the $x$-$y$ arc $\gamma'$.}
    \label{surg}
\end{figure}

\begin{proof}
    Let $S=S_g^b$ and fix two points $x,y$ on distinct boundary components of $S$. Let $\gamma$ and $\eta$ be two nonisotopic arcs from $x$ to $y$ in minimal position. If their interiors intersect, apply the same surgery as in Lemma~\ref{NAconnected} at the first intersection along $\eta$ starting from $y$, choosing the resulting arc $\gamma'$ from $x$ to $y$; see Figure~\ref{surg}. Since it joins distinct boundary components, $\gamma'$ is essential and nonseparating.
    Iterating this surgery gives a path from $[\gamma]$ to $[\eta]$ in $\mathcal{N\!A}_{(0)}(S)$, proving its connectedness.
\end{proof}

\begin{remark}
    The preceding surgery argument relies on the fact that any arc joining distinct boundary components is nonseparating. When $b=1$, the $x$-$y$ arc obtained by surgery may be separating, while the $y$-$y$ arc does not represent a vertex of $\mathcal{N\!A}(S)$. This is why the same surgery argument does not apply directly to the case $b=1$.
\end{remark}

\begin{proof}[Proof of Proposition~\ref{NA1} for $b\geq2$]
    Let $S=S_g^b$ with $g\geq 1$ and $b\geq 2$. By Lemma~\ref{NA2-connected}, any two vertices $u,v\in\mathcal{N\!A}(S)$ can be joined by a path $u=c_1,\ldots,c_n=v$ in $\mathcal{N\!A}_{(0)}(S)$.
    
    Next, it remains only to remove the bad edges from this path, namely those edges that do not belong to $\mathcal{N\!A}(S)$.
    Consider the case where two consecutive vertices $c_i$ and $c_{i+1}$ in the path have disjoint representatives $\gamma_i$ and $\gamma_{i+1}$ such that $S\cut(\gamma_i\cup\gamma_{i+1})$ has two components, namely $P$ and $Q$.
    Then at least one of these components, say $P$, has positive genus. Indeed, cutting $S$ along $\gamma_i$ yields a surface homeomorphic to $S_g^{b-1}$. Then $\gamma_{i+1}$ separates this surface into $P$ and $Q$, which have $b$ boundary components in total. Since $\chi(P)+\chi(Q)=\chi(S)+2$, the Euler characteristic formula gives $g(P)+g(Q)=g\geq 1$.
    
    In this case, up to a change of coordinates, the configuration is as shown in Figure~\ref{NA2_3}, and we may choose a nonseparating simple proper arc $\gamma'$ in $P$, with endpoints corresponding to $x$ and $y$, such that both $\gamma_i \cup \gamma'$ and $\gamma_{i+1} \cup \gamma'$ are nonseparating in $S$.

    \begin{figure}[htbp]
        \centering
        \includegraphics[width=0.5\textwidth]{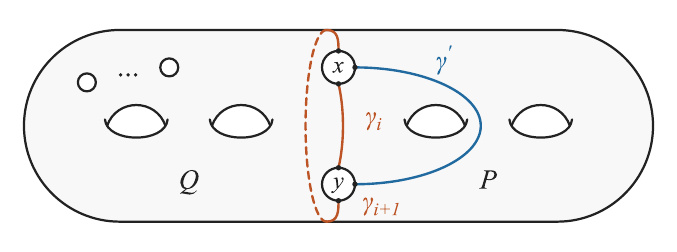}
        \caption{All three arcs join $x$ to $y$. For clarity, their endpoints are shown separately on each boundary component.}
        \label{NA2_3}
    \end{figure}

    This construction yields a path in $\mathcal{N\!A}(S)$ connecting $c_i$ and $c_{i+1}$ through $[\gamma']$. Iterating this process as needed, we obtain a path in $\mathcal{N\!A}(S)$ connecting $v$ to $u$. This completes the proof that $\mathcal{N\!A}(S)$ is connected.
\end{proof}

\section{Theorem~\ref{thm1} for Surfaces of Positive Genus}
\label{sec:generation}

In this section, we prove Theorem~\ref{thm1} for surfaces of positive genus by induction on the poset introduced in Section~\ref{sec:intro}. At each step, we consider the action of the mapping class group on the corresponding graph defined in Section~\ref{sec:graphs}. We use the induction hypothesis to show that a vertex stabilizer is contained in the subgroup generated by the Humphries generators (Proposition~\ref{stab}).
Since the graph is connected and the action is transitive on vertices, Lemma~\ref{ml} implies that the mapping class group is generated by this stabilizer together with one suitably chosen element for each orbit of edges.

\begin{figure}[htbp]
    \centering
    \makebox[\textwidth][c]{\includegraphics[width=150mm]{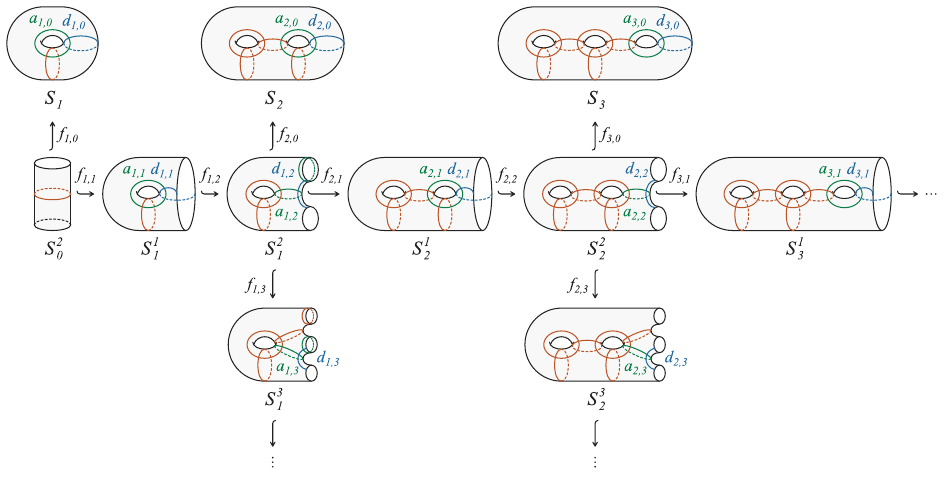}}
    \caption{At each step we add the nonseparating curve $a_{g,b}$ and, when $g=1$ and $b\geq2$, a boundary-parallel curve as well. The new curves are shown in green.}
    \label{L}
\end{figure}

\q{The inductive step}
Figure~\ref{L} illustrates the inclusions from Figure~\ref{f2} used in the induction for surfaces of positive genus, together with the corresponding Humphries curves. The arrows represent incompressible inclusions of surfaces, and the curves shown in green are those added at each step of the induction.
    
Throughout this section, let $S=S_g^b$ be a surface of positive genus. We observe that for every surface in Figure~\ref{L} except the annulus, there is a unique surface that points to it. Let $S^-$ denote that surface, and let $f_{g,b}:S^-\hookrightarrow S$ denote the corresponding incompressible inclusion.
The map $f_{g,b}$ naturally induces the well-defined inclusion homomorphism $\eta_{g,b} : \mathrm{Mod}(S^-) \to \mathrm{Mod}(S)$, i.e. an element $[f]\in \mathrm{Mod}(S^-)$ can be extended by the identity outside $S^-$ to a self-homeomorphism of $S$ and this extension is well-defined up to isotopy.

We choose the Humphries generators for $S^-$ and $S$ as in Figure~\ref{L} so that the following \emph{compatibility condition} holds. 
\begin{equation}\label{eq:compatibility}
    \eta_{g,b}(\mathrm{Humph}(S^-))\subset \mathrm{Humph}(S).
\end{equation}
More precisely, if $\{\alpha_1,\cdots, \alpha_k\}$ is the set of Humphries generators for $S^-$, and $\{\alpha_1',\cdots, \alpha_\ell'\}$ is the set of Humphries generators for $S$, then $\eta_{g,b}(\alpha_i) = \alpha_i'$ for every $1\leq i \leq k$.

We assume that $\alpha_i'$ is the Dehn twist about the simple closed curve $a_i$ in $S$. At each step of the induction, we add the nonseparating curve $a_{g,b}=a_\ell$ shown in green in Figure~\ref{L}. When $g=1$ and $b\geq2$, we also add a boundary-parallel curve $a_{\ell-1}$. Thus $\ell=k+2$ in this case and $\ell=k+1$ otherwise. Let $\alpha_{g,b}=\alpha_\ell'=T_{a_\ell}$.

As shown in Figure~\ref{f3}, we fix a standard arc or curve $d_{g,b}$ in $S$ such that
$$f_{g,b}(S^-)\cap d_{g,b}=\emptyset \quad\text{and}\quad S\cut d_{g,b}\cong S^-.$$
Let $\mathrm{Stab}([d_{g,b}])$ denote the stabilizer of $[d_{g,b}]$ in $\mathrm{Mod}(S)$ and $\mathrm{Stab}(\overrightarrow{[d_{g,b}]})$ denote the stabilizer of $[d_{g,b}]$ in $\mathrm{Mod}(S)$ that preserves the orientation of $[d_{g,b}]$, where $[d_{g,b}]$ denotes its isotopy class relative to its endpoints when $d_{g,b}$ is an arc.

The following proposition serves as the inductive step. 

\begin{prop}\label{stab}
   If $\mathrm{Mod}(S^-)$ is generated by $\mathrm{Humph}(S^-)$, then $\mathrm{Stab}([d_{g,b}])$ is contained in the subgroup generated by $\mathrm{Humph}(S)$.
\end{prop}

\begin{figure}[htbp]
    \centering
    \includegraphics[width=0.55\textwidth]{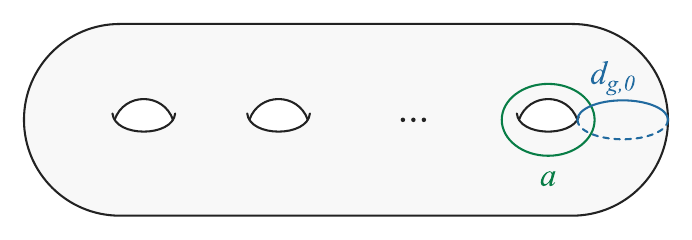}
    \caption{The curves $a$ and $d_{g,0}$ used to reverse the orientation of $d_{g,0}$.}
    \label{fStab}
\end{figure}

\begin{proof}
    If $b>0$, $d_{g,b}$ is an arc with distinct endpoints on $\partial S$. Since each mapping class fixes the boundary pointwise, it cannot reverse the orientation of $d_{g,b}$. Hence $\mathrm{Stab}([d_{g,b}]) = \mathrm{Stab}(\overrightarrow{[d_{g,b}]}) \cong \mathrm{Mod}(S^-)$. By the hypothesis and the compatibility condition \eqref{eq:compatibility}, we have
    $$\mathrm{Stab}([d_{g,b}])=\eta_{g,b}\bigl(\langle\mathrm{Humph}(S^-)\rangle\bigr)\subseteq\langle\mathrm{Humph}(S)\rangle.$$
    
    For closed surfaces, we have the short exact sequence
    $$ 1 \rightarrow \mathrm{Stab}(\overrightarrow{[d_{g,b}]}) \rightarrow \mathrm{Stab}([d_{g,b}]) \rightarrow \Z / 2 \rightarrow 1.$$
    Then a generating set for $\mathrm{Stab}([d_{g,b}])$ is obtained from a generating set for $\mathrm{Stab}(\overrightarrow{[d_{g,b}]})$ by adding lifts of a generator of $\Z /2$. 
     
    Since $T_{d_{g,0}}$ is the image under $\eta_{g,0}$ of a Dehn twist about one of the two boundary components created by cutting along $d_{g,0}$, the induction hypothesis and the compatibility condition \eqref{eq:compatibility} imply $T_{d_{g,0}}\in\langle\mathrm{Humph}(S_g^0)\rangle$.

    In Figure \ref{fStab}, since $T_a T^2_{d_{g,0}} T_a \in \langle \mathrm{Humph}(S)\rangle$ switches the orientation of $d_{g,0}$, it represents the nontrivial coset of $\mathrm{Stab}(\overrightarrow{[d_{g,b}]})$ in  $\mathrm{Stab}([d_{g,b}])$. We need to show that $\mathrm{Stab}(\overrightarrow{[d_{g,b}]})$ is contained in $\langle\mathrm{Humph}(S)\rangle$.
    The inclusion homomorphism $\eta_{g,b}$ surjects onto $\mathrm{Stab}(\overrightarrow{[d_{g,b}]})$. Together with the compatibility condition \eqref{eq:compatibility}, we have $$\mathrm{Stab}(\overrightarrow{[d_{g,b}]}) = \eta_{g,b}(\langle\mathrm{Humph}(S^-)\rangle) \subset \langle \mathrm{Humph}(S)\rangle$$
    and we are done.
\end{proof}

\q{A group-theoretic lemma}
We use the following fact from geometric group theory to obtain a generating set for $\mathrm{Mod}(S)$. If a group $G$ acts by graph automorphisms on a connected graph $X$ and if $D$ is a subgraph of $X$ whose $G$-translates cover $X$, then $G$ is generated by the set
$$\{g\in G\mid gD\cap D\ne\emptyset\}.$$
Here is the version we apply to the action of $\mathrm{Mod}(S)$ on the corresponding graph.

\begin{lemma}\label{ml}
    Suppose a group $G$ acts by graph automorphisms on a connected graph $X$, transitively on its vertices. Fix a vertex $\tilde v\in X$. Choose representatives $\tilde e_1,\ldots,\tilde e_m$ of the $G$-orbits of unoriented edges, each having one endpoint $\tilde v$, and denote the other endpoint by $\tilde v_i$. For each $i$, choose an element $h_i\in G$ with $h_i(\tilde v_i)=\tilde v$. Then $G$ is generated by the stabilizer of $\tilde v$ together with the elements $h_i$.
\end{lemma}

\begin{proof}
    Let $H$ be the subgroup generated by the stabilizer of $\tilde v$ and the elements $h_i$. By the choice of edge representatives, the stabilizer and the elements $h_i^{\pm1}$ allow us to move $\tilde v$ to any adjacent vertex. Since $X$ is connected, $H$ acts transitively on its vertices. As $H$ also contains the stabilizer of $\tilde v$, we have $H=G$.
\end{proof}

We now apply Lemma~\ref{ml} to the action of $\mathrm{Mod}(S)$ on $\hat{\mathcal{N}}(S)$ when $b=0$ and on $\mathcal{N\!A}(S)$ when $b>0$. When $b>0$, we take $x$ and $y$ to be the endpoints of $d_{g,b}$.
Indeed, $\mathrm{Mod}(S)$ acts on these graphs since homeomorphisms take vertices to vertices and preserve geometric intersection numbers and the connectedness of complements.

\begin{proof}[Proof of Theorem \ref{thm1} for $g>0$]
    We proceed by induction on the poset introduced in Section~\ref{sec:intro}, following the inclusions in Figure~\ref{L}.

    The base case is the annulus $S_0^2$, whose mapping class group is isomorphic to $\Z$ and is generated by the Dehn twist about the core curve. By induction, suppose that $\mathrm{Mod}(S^-)$ is generated by $\mathrm{Humph}(S^-)$. We consider three cases according to the number of boundary components of $S$.

    \q{Case 1} Suppose that $b=0$. $\mathrm{Mod}(S_g)$ acts transitively on the vertices of $\hat{\mathcal{N}}(S_g)$ and it also acts transitively on pairs of vertices that are connected by an edge. 
    Since $i(\alpha_{g,0}([d_{g,0}]), [d_{g,0}]) $ 
    $= 1$, by Lemma \ref{ml}, $\mathrm{Mod}(S_g) = \langle \mathrm{Stab}([d_{g,0}]), \alpha _{g,0}\rangle \subset \langle \mathrm{Humph}(S_g)\rangle$.

    \q{Case 2} Suppose that $b=1$. $\mathrm{Mod}(S_{g}^1)$ acts transitively on the vertices of $\mathcal{N\!A}(S_{g}^1)$, but there are two types of edges in the quotient, where the vertices it connects are linked or unlinked respectively. When $g=1$, only the linked type occurs.
    The vertices $\alpha_{g,1}([d_{g,1}])$ and $[d_{g,1}]$ are linked. Moreover, $i(\alpha_{g,1}([d_{g,1}]), [d_{g,1}]) = 0 $, and $S_g^1\setminus\bigl(\alpha_{g,1}(d_{g,1})\cup d_{g,1}\bigr)$ is connected.
    For $g\geq 2$, choose the curves $c$ and $e$ in Figure~\ref{case2-unlinked}, each intersecting $a:=\alpha_{g,1}(d_{g,1})$ once. Applying twists in opposite directions gives an arc $T_c^{-1}T_e(a)$ which, up to isotopy, is disjoint from and unlinked with $a$, and their union is nonseparating. Applying $\alpha_{g,1}^{-1}$ gives an unlinked edge joining $[d_{g,1}]$ to $h([d_{g,1}])$, where
    $$h=\alpha_{g,1}^{-1}T_c^{-1}T_e\alpha_{g,1} \in\langle\mathrm{Stab}([d_{g,1}]),\alpha_{g,1}\rangle,$$ since $c$ and $e$ are disjoint from $d_{g,1}$. Thus, $\mathrm{Mod}(S_{g}^1) = \langle \mathrm{Stab}([d_{g,1}]), \alpha _{g,1}\rangle \subset \langle \mathrm{Humph}(S_{g}^1)\rangle$.

    \begin{figure}[htbp]
        \centering
        \makebox[\textwidth][c]{\includegraphics[width=140mm]{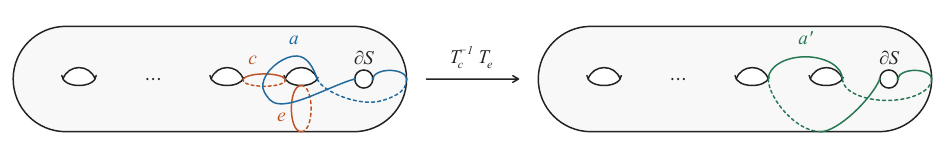}}
        \caption{The curves $c,e$ and the arcs $a=\alpha_{g,1}(d_{g,1})$ and $a'=T_c^{-1}T_e(a)$ in Case 2. Dashed portions lie on the back of the surface.}
        \label{case2-unlinked}
    \end{figure}

    \q{Case 3} Suppose that $b\geq2$.
    Let $\beta_1$ and $\beta_2$ denote the boundary components containing $x$ and $y$, respectively. When $g=1$, we choose the labels so that $a_{\ell-1}$ is parallel to $\beta_1$.

    The group $\mathrm{Mod}(S_g^b)$ acts transitively on the vertices of $\mathcal{N\!A}(S_g^b)$, and there are two types of edges in the quotient, as shown in Figure~\ref{case3}.

    \begin{figure}[htbp]
        \centering
        \includegraphics[width=0.6\textwidth]{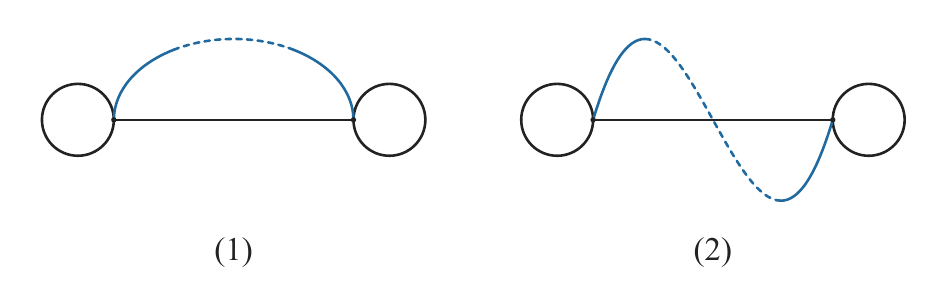}
        \caption{The two types of edges in $\mathcal{N\!A}(S_g^b)$.}
        \label{case3}
    \end{figure}

    We have $i(\alpha_{g,b}([d_{g,b}]),[d_{g,b}])=0$, and $S_g^b\setminus \bigl(\alpha_{g,b}(d_{g,b})\cup d_{g,b}\bigr)$ is connected. Thus the vertices $\alpha_{g,b}([d_{g,b}])$ and $[d_{g,b}]$ span an edge of type (2). Similarly, $T_{\beta_1}^{-1}\alpha_{g,b}$ gives an edge of type (1).

    Let $H=\langle\mathrm{Humph}(S_g^b)\rangle$. By Lemma~\ref{ml} and Proposition~\ref{stab}, we obtain
    $$\mathrm{Mod}(S_g^b) =\langle\mathrm{Stab}([d_{g,b}]), 
    \alpha_{g,b},T_{\beta_1}\rangle =\langle H,T_{\beta_1}\rangle.$$

    When $g=1$, we have $T_{\beta_1}=T_{a_{\ell-1}}\in H$, so $\mathrm{Mod}(S_g^b)=H$.

    When $g\geq2$, the boundary twist $T_{\beta_1}$ is central, so $H$ is a normal subgroup of $\mathrm{Mod}(S_g^b)$. Since $H$ contains a Dehn twist about a nonseparating curve and all such twists are conjugate, every nonseparating Dehn twist belongs to $H$.

    To see that $T_{\beta_1}$ also belongs to $H$, we recall the star relation on $S_1^3$ \cite[Section~5.2.3]{MCG}. Take the boundary curves $d_1,d_2,d_3$ and the interior curves $c_1,c_2,c_3,b$ configured and labelled as in Figure~\ref{star-relation}.
    Then $$(T_{c_1}T_{c_2}T_{c_3}T_b)^3 =T_{d_1}T_{d_2}T_{d_3}.$$

    \begin{figure}[htbp]
        \centering
        \includegraphics[width=0.25\textwidth]{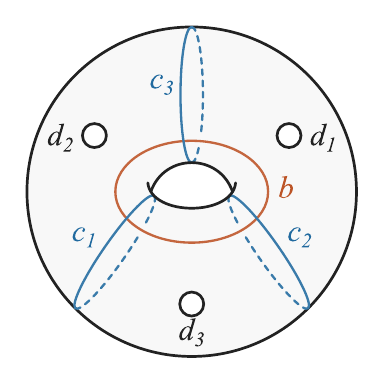}
        \caption{The curves in the star relation on $S_1^3$.}
        \label{star-relation}
    \end{figure}

    By the star relation, $T_{\beta_1}$ is a product of Dehn twists about nonseparating curves in $S_g^b$ and their inverses. Hence $T_{\beta_1}\in H$, and $\mathrm{Mod}(S_g^b)=H$.

    \begin{figure}[htbp]
        \centering
        \includegraphics[width=0.4\textwidth,trim=0mm 0mm 107.486034mm 0mm,clip]{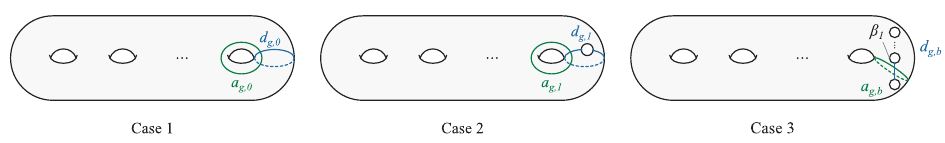}\hfill
        \includegraphics[width=0.4\textwidth,trim=52.513966mm 0mm 54.972067mm 0mm,clip]{Fig/3.pdf}
        \par\medskip
        \includegraphics[width=0.4\textwidth,trim=105.027933mm 0mm 0mm 0mm,clip]{Fig/3.pdf}
        \caption{The configurations in Cases 1 ($b=0$), 2 ($b=1$), and 3 ($b\geq2$). The green curve $a_{g,b}=a_\ell$ defines $\alpha_{g,b}=T_{a_{g,b}}$, and the blue curve or arc is $d_{g,b}$.}
        \label{f3}
    \end{figure}

    Thus, we conclude that $\mathrm{Mod}(S)$ is generated by $\mathrm{Humph}(S)$.
\end{proof}

\q{Remark} When $g=1$ and $b\geq 2$, the set of Humphries generators includes $b-1$ additional Dehn twists about boundary-parallel curves. However, when $g\geq 2$, no Dehn twists about separating curves are required, since any boundary-parallel Dehn twist can be expressed as a product of Dehn twists about nonseparating curves via the star relation. This relation holds on $S_1^3$; the assumption $g\geq 2$ allows an embedding for which the other two boundary curves are nonseparating; see \cite[Sections~4.4.4 and~5.2.3]{MCG}.
Moreover, when $g=1$ and $b\geq 2$, none of these $b-1$ boundary twists can be omitted from this generating set, since
$$
H_1(\mathrm{Mod}(S_1^b);\mathbb{Z})\cong\mathbb{Z}^b,
$$
and all nonseparating Dehn twists have the same image in the abelianization; see \cite[Section~5.1.3]{MCG}. Deleting any one of these boundary twists would therefore leave images generating a subgroup of rank at most $b-1$.

\section{Theorem~\ref{thm1} for Surfaces of Genus Zero}\label{sec:genus-zero}

For $S_0^b$ with $b\geq2$, let $\beta_b$ denote the outer boundary component in Figure~\ref{f1}, and label the remaining boundary components $\beta_1,\ldots,\beta_{b-1}$ from left to right. For $1\leq i\leq b-1$, let $T_i$ denote the Dehn twist about the boundary component $\beta_i$. For $1\leq i<j\leq b-1$, let $a_{i,j}$ denote the arc joining $\beta_i$ and $\beta_j$ in Figure~\ref{f1}, and let $T_{i,j}$ denote the Dehn twist determined by $a_{i,j}$. With this notation, the Humphries generating set introduced in Section~\ref{sec:intro} is
$$
G_b:=\mathrm{Humph}(S_0^b) =\{T_i\}_{i=1}^{b-1} \cup\{T_{i,j}\}_{1\leq i<j\leq b-1}.
$$
For the sphere and the disk, we take the empty set.

It remains to show that $G_b$ generates $\mathrm{Mod}(S_0^b)$ for $b\geq3$. We prove this by induction on $b$, following the same strategy as in Section~\ref{sec:generation}. Note that when $b=3$, the surface $S_0^3$ is a pair of pants, whose mapping class group is generated by its three boundary twists \cite[Section~3.6.4]{MCG}. Since $T_{1,2}$ is the twist about $\beta_3$, these are precisely the elements of $G_3$.

\begin{proof}[Proof of Theorem~\ref{thm1} for $g=0$]
    We now suppose that $b>3$ and that $G_{b-1}$ generates $\mathrm{Mod}(S_0^{b-1})$.

    First, we define the graph $\mathcal{G}$ as follows. Fix $x_i$ on $\beta_i$, where $i =1,2,3$. Vertices are isotopy classes of simple proper arcs connecting $x_2$ to $x_j$, $j = 1,3$, and edges join disjoint arcs with nonseparating union, i.e. an edge joins two vertices that don't have the same endpoints and are disjoint.

    To see that $\mathcal G$ is connected, first join two $x_2$-$x_1$ vertices by a path in $\mathcal{N\!A}_{(0)}(S_0^b)$, using Lemma~\ref{NA2-connected}.
    Each consecutive pair has disjoint representatives whose union separates $S_0^b$. In the component of the cut surface containing $\beta_3$, choose an arc joining $x_2$ to $x_3$ and insert its isotopy class between the two vertices.
    This gives a path in $\mathcal G$. Every $x_2$--$x_3$ vertex has an $x_2$--$x_1$ neighbour. Hence $\mathcal G$ is connected.

    The quotient $\mathcal{G}/\mathrm{Mod}(S_0^b)$ has two vertices and two types of edges. We choose representatives $e_1,e_2$ of the two edge orbits with a common endpoint $v$, and denote their other endpoints by $w_1,w_2$, respectively. The chosen representatives are shown in Figure~\ref{graphlift}.

    \begin{figure}[htbp]
        \centering
        \includegraphics[width=0.65\textwidth]{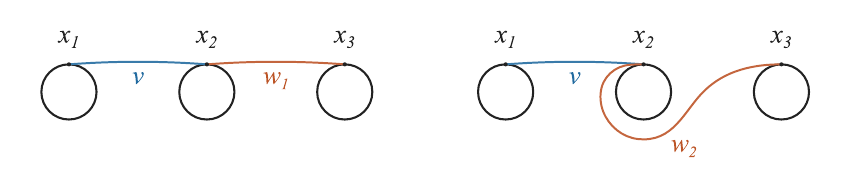}
        \caption{Lifts of two types of edges.}
        \label{graphlift}
    \end{figure}

    By the fact stated before Lemma~\ref{ml}, together with $T_2(w_1)=w_2$, we obtain
    $$\mathrm{Mod}(S_0^b) =\langle\mathrm{Stab}(v),\mathrm{Stab}(w_1),T_2\rangle.$$

    On each surface obtained by cutting along a representative of $v$ or $w_1$, we use the standard arrangement of joining arcs in Figure~\ref{f1}, treating the two boundary components joined by the arc as a single boundary component.
    We apply the induction hypothesis to obtain generating sets for the two stabilizers, omitting $\beta_b$ in each case. Let $H_b$ be the union of these generating sets and $\{T_2\}$.
    Then $H_b$ generates $\mathrm{Mod}(S_0^b)$ and consists of the boundary twists $T_1,\ldots,T_{b-1}$ together with Dehn twists about curves enclosing two or three boundary components. It remains to show that every element of $H_b$ belongs to $\langle G_b\rangle$.

    To see this, we recall the lantern relation on $S_0^4$ \cite[Section~5.1.1]{MCG}. Take the boundary curves $b_1,b_2,b_3,b_4$ and the interior curves $x,y,z$ configured and labelled as in Figure~\ref{lantern-relation}. Then
    $$T_xT_yT_z=T_{b_1}T_{b_2}T_{b_3}T_{b_4}.$$

    \begin{figure}[htbp]
        \centering
        \includegraphics[width=0.25\textwidth]{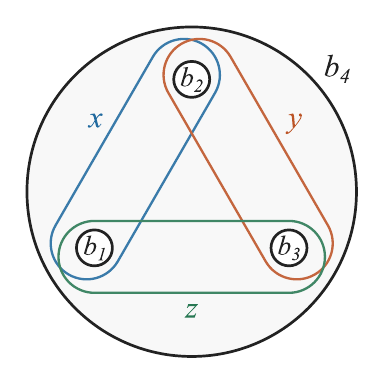}
        \caption{The curves in the lantern relation on $S_0^4$.}
        \label{lantern-relation}
    \end{figure}

    By applying the lantern relation, each of these twists about three boundary components can be expressed as a product of the corresponding twists $T_{i,j}$ and boundary twists and their inverses. The curves enclosing two boundary components in these lantern relations are the standard curves defining the corresponding generators $T_{i,j}$. Consequently, $G_b$ generates $\mathrm{Mod}(S_0^b)$. This completes the proof of Theorem~\ref{thm1}.
\end{proof}

\begin{figure}[htbp]
    \centering
    \makebox[\textwidth][c]{\includegraphics[width=140mm]{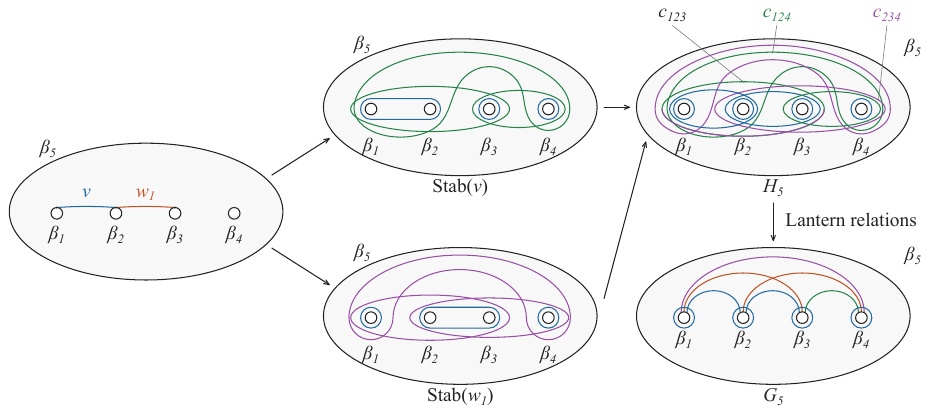}}
    \caption{The lantern relation expresses the twists in $H_5$ about curves enclosing three boundary components in terms of elements of $G_5$. The elements of $G_5\setminus H_5$ are indicated in orange.}
    \label{genus-zero-induction}
\end{figure}

\begin{example}[$b=5$]\label{example-genus-zero}
    We illustrate the inductive step for $S_0^5$. Cutting along an arc representing either $v$ or $w_1$ gives $S_0^4$. Applying the induction hypothesis to the two stabilizers gives the generators shown in Figure~\ref{genus-zero-induction}. Together with $T_2$, these form the generating set $H_5$. The additional twists are about curves enclosing
    $\{\beta_1,\beta_2,\beta_3\}$,
    $\{\beta_1,\beta_2,\beta_4\}$, and
    $\{\beta_2,\beta_3,\beta_4\}$.
    Applying the lantern relation to these curves expresses their twists as products of elements of $G_5$ and their inverses. Thus $\langle H_5\rangle\subseteq\langle G_5\rangle$.
\end{example}

\section{Minimality}
\label{sec:minimality}

We now prove Theorem~\ref{thm:minimality}. For closed surfaces of genus $g\geq 2$, we follow Humphries's argument using the symplectic representation
\cite{Humphries1979}.
Andrew Putman~\cite{Putman2026} suggested the extension of this argument to surfaces with boundary and pointed out that the required result on symplectic transvections is implicit in the work of Brown and Humphries
\cite{BrownHumphries1986}.

Let $H=H_1(S_g^b;\mathbb{Z}/2\mathbb{Z})$, and let $\omega:H\times H\to\mathbb{Z}/2\mathbb{Z}$ denote the mod-$2$ intersection form. A Dehn twist about a curve $c$ acts on $H$ by
$$
 \tau_{[c]}(z)=z+\omega(z,[c])[c].
$$
In particular, separating twists act trivially on $H$.

\begin{lemma}\label{lem:span-H}
    For $g\geq 1$, the homology classes of the nonseparating curves in any Dehn-twist generating set of $\mathrm{Mod}(S_g^b)$ span $H$.
\end{lemma}

\begin{proof}
    Let $W$ be the span of these classes. Every generating twist, and hence every mapping class, acts trivially on $H/W$. For any nonseparating curve $c$, choose $z\in H$ with $\omega(z,[c])=1$. Then 
    $$[c]=\tau_{[c]}(z)-z\in W.$$
    Since such curve classes span $H$, we have $W=H$.
\end{proof}

We now turn to the proof of Theorem~\ref{thm:minimality}. The following table summarizes the minimum cardinalities of Dehn-twist generating sets of $\mathrm{Mod}(S_g^b)$.

\begin{center}
    \renewcommand{\arraystretch}{1.6}
    \setlength{\tabcolsep}{18pt}
    \begin{tabular}{c|c|c|c}
        & $g=0$ & $g=1$ & $g\geq2$ \\
        \hline
        $b=0$ & $0$ & $2$ & $2g+1$ \\
        \hline
        $b\geq1$
        & \rule{0pt}{1.8em}$\displaystyle\binom{b}{2}$
        & $2b$ & $2g+b$ \\[5pt]
    \end{tabular}
\end{center}

\begin{proof}[Proof of Theorem~\ref{thm:minimality}]
    We proceed in four cases.
    
    \q{Case 1: $g\geq2$, $b\geq0$} Write $d=\dim H$, so $d=2g$ when $b=0$ and $d=2g+b-1$ when $b\geq 1$. Suppose that $T_{c_1},\ldots,T_{c_m}$ generate $\mathrm{Mod}(S_g^b)$.
    By Lemma~\ref{lem:span-H}, we have $m\geq d$. Suppose now that $m=d$. Then the classes $v_i=[c_i]$ form a basis of $H$.

    Let $R$ be the kernel of $\omega$. For $b\geq1$, $R$ is spanned by the boundary classes, whose only relation is that their sum is zero. Thus $\dim R=b-1$. For $b=0$, we have $R=0$.
    In either case, $\dim(H/R)=2g$. Every vector in $H\setminus R$ can be represented by a nonseparating simple closed curve. The change of coordinates principle therefore shows that $\mathrm{Mod}(S_g^b)$ acts transitively on $H\setminus R$.

    As in Humphries's argument \cite[Proposition~6.5]{MCG}, let $X$ be the graph with vertices $v_1,\ldots,v_d$, where $v_i$ and $v_j$ are joined by an edge if $\omega(v_i,v_j)=1$. For $z=\sum_i\epsilon_i v_i$, let $X(z)$ be the full subgraph on the vertices with $\epsilon_i=1$.
    Write $\chi$ for the mod-$2$ Euler characteristic. If $\omega(z,v_i)=0$, then $\tau_{v_i}(z)=z$. Otherwise, $X(\tau_{v_i}(z))$ is obtained from $X(z)$ by adding or deleting the vertex $v_i$ and an odd number of incident edges. Hence
    $$\chi(X(\tau_{v_i}(z)))=\chi(X(z)).$$
    Thus $\chi(X(z))$ is preserved by every generating twist, and hence by the whole mapping class group.

    The images of $v_1,\ldots,v_d$ span $H/R$, whose dimension is $2g\geq4$. We can therefore choose four basis vectors whose images in $H/R$ are linearly independent. Without loss of generality, assume they are $v_1,v_2,v_3,v_4$. In particular, $v_1\notin R$ and $\chi(X(v_1))=1$.

    If two of these four vertices, say $v_i$ and $v_j$, are not joined by an edge, put $z=v_i+v_j$. Since their images in $H/R$ are different, the image of $z$ is nonzero. Thus $z\notin R$.
    The graph $X(z)$ has two vertices and no edges, and hence $\chi(X(z))=0$. Otherwise, the four vertices span a complete graph. Put $z=v_1+v_2+v_3$. Since $\omega(z,v_4)=1$, we have $z\notin R$, while $X(z)$ is a triangle and again $\chi(X(z))=0$.

    In either case, $v_1$ and $z$ lie in the same orbit but their associated subgraphs have different mod-$2$ Euler characteristics, a contradiction. Therefore $m\geq d+1$. The generating sets in Figure~\ref{f1} have exactly these sizes, so they are minimal.

    \q{Case 2: $g=1$, $b\geq1$} By Lemma~\ref{lem:span-H}, any Dehn-twist generating set contains at least $\dim H=b+1$ nonseparating twists. Moreover,
    $$H_1(\mathrm{Mod}(S_1^b);\mathbb{Z})\cong\mathbb{Z}^b,$$
    so the abelianization argument in Section~\ref{sec:generation} shows that at least $b-1$ separating twists are also needed. The resulting lower bound is $2b$, which equals the size of $\mathrm{Humph}(S_1^b)$.

    \q{Case 3: $g=0$, $b\geq1$}
    We have the standard decomposition  
    $$\mathrm{Mod}(S_0^b)\cong PB_{b-1}\times\mathbb{Z}^{b-1},$$
    where $PB_n$ denotes the pure braid group on $n$ strands, with $PB_0$ taken to be the trivial group; see \cite[Corollary~3]{BellingeriGervais2012} and \cite[Section~2.1]{Ikeda2018}.
    Since $H_1(PB_{b-1};\mathbb{Z})\cong \mathbb{Z}^{\binom{b-1}{2}}$ by \cite[Section~9.3]{MCG},
    we obtain
    $$  H_1(\mathrm{Mod}(S_0^b);\mathbb{Z}) \cong\mathbb{Z}^{\binom{b-1}{2}+b-1}    =\mathbb{Z}^{\binom{b}{2}}.$$
    By Theorem~\ref{thm1}, $\mathrm{Humph}(S_0^b)$ is a generating set of cardinality $\binom{b}{2}$, and hence is minimal.

    \q{Case 4: The torus and the sphere} Suppose that $S$ is the torus or the sphere.
    For the torus, $\dim H=2$ gives a lower bound of two by Lemma~\ref{lem:span-H}. Thus the two Dehn twists shown in Figure~\ref{f1} form a minimal generating set.
    For the sphere, the mapping class group is trivial, and the empty set is minimal.
\end{proof}

\bibliographystyle{plain}
\bibliography{ref}

\end{document}